\documentclass[11pt,reqno]{amsart}

\usepackage[T1]{fontenc}
\usepackage{lmodern,mathtools,amssymb,microtype}
\usepackage[a4paper,textwidth=158mm,textheight=239mm,centering]{geometry}
\usepackage[unicode,hidelinks]{hyperref}
\hypersetup{pdftitle={A decomposition theory for TF equivalence},pdfauthor={Jindong Yan and Shenglin Zhu}}
\newtheorem{mainthm}{Theorem}

\newtheorem{thm}{Theorem}[section]
\newtheorem{prop}[thm]{Proposition}
\newtheorem{lem}[thm]{Lemma}
\newtheorem{cor}[thm]{Corollary}
\theoremstyle{definition}

\newtheorem{ex}[thm]{Example}
\numberwithin{equation}{section}
\DeclareMathOperator{\Hom}{Hom}
\DeclareMathOperator{\Pos}{Pos}
\DeclareMathOperator{\conv}{conv}
\DeclareMathOperator{\relint}{relint}
\DeclareMathOperator{\Span}{span}

\DeclareMathOperator{\cone}{cone}
\newcommand{\B}{\mathcal B}
\newcommand{\T}{\mathcal T}
\newcommand{\F}{\mathcal F}
\newcommand{\Tb}{\overline{\mathcal T}}
\newcommand{\Fb}{\overline{\mathcal F}}
\newcommand{\W}{\mathcal W}
\newcommand{\Ht}{\mathcal H}
\newcommand{\Qt}{\mathcal Q}
\newcommand{\Z}{\mathbb Z}
\newcommand{\R}{\mathbb R}
\newcommand{\C}{\mathbb C}
\newcommand{\Q}{\mathbb Q}
\newcommand{\Rp}{\mathbb R_{>0}}
\newcommand{\Rn}{\mathbb R_{\ge0}}
\newcommand{\TF}{\mathrm{TF}}
\newcommand{\modA}{\operatorname{mod} A}
\newcommand{\projA}{\operatorname{proj} A}
\newcommand{\cl}[1]{\overline{[#1]_{\TF}}}
\newcommand{\tf}[1]{[#1]_{\TF}}
\newcommand{\ccan}{C_{\mathrm{can}}}
\newcommand{\weightspace}{\operatorname{Hom}_{\mathbb Z}(K_0(\operatorname{mod} A),\mathbb R)}
\newcommand{\weightlattice}{\operatorname{Hom}_{\mathbb Z}(K_0(\operatorname{mod} A),\mathbb Z)}
\theoremstyle{remark}
\newtheorem{rem}[thm]{Remark}

\newcommand{\TFDecompositionStatement}{%
\begin{enumerate}
\renewcommand{\labelenumi}{(\alph{enumi})}
\item For every \(\theta\in\weightspace\), the cone
\(\cl\theta\) is pointed, simplicial and polyhedral. The class
\(\tf\theta\) is open in its closure and contains its relative
interior. Moreover,
\[
 \#\{\text{extreme rays of }\cl\theta\}
 =\dim\tf\theta=\dim\cl\theta\leq n.
\]
Write this dimension as \(r\), and choose one nonzero vector
\(a_i\) on each extreme ray. The vectors \(a_1,\ldots,a_r\) are
linearly independent, pairwise TF compatible, and real TF
indecomposable. Every \(\eta\in\cl\theta\) has a unique expansion
\[
 \eta=\sum_{i=1}^r\lambda_i a_i,
 \qquad \lambda_i\geq0.
\]
Its summand vectors form the
unique decomposition of \(\eta\), up to permutation, into pairwise
TF-compatible real TF indecomposable vectors on distinct rays.
These summand vectors are independent of the scaling chosen for
the \(a_i\). Their number is at most \(r\), with equality precisely
when \(\eta\in\relint\cl\theta\).

\item Let
\(g\in\operatorname{Hom}_{\mathbb Z}
(K_0(\operatorname{mod}A),\mathbb Z)\),
and put \(r=\dim[g]_{\mathrm{TF}}\).
There exist distinct pairwise TF-compatible integral TF
indecomposable vectors \(a_1,\ldots,a_r\) and positive integers
\(m_1,\ldots,m_r\) such that
\[
 g=\sum_{i=1}^{r}m_i a_i.
\]
This decomposition is unique up to permutation. We have
\[
\begin{gathered}
 \cl g=\sum_{i=1}^r\Rn a_i,
 \qquad
 \tf g=\sum_{i=1}^r\Rp a_i,\\
 \weightlattice\cap\Span_\R\cl g
 =\bigoplus_{i=1}^r\Z a_i.
\end{gathered}
\]
Consequently, every TF class containing a rational weight is the
relative interior of its closure.
\end{enumerate}
The decomposition of zero is the empty sum, and its closure has
no extreme rays.
}

\newcommand{\FiniteRealizationStatement}{%
Let \(g\in\weightlattice\), and put \(r=\dim\tf g\).
There is a module \(M_g\) which is a direct sum of exactly \(n\)
pairwise nonisomorphic indecomposable modules such that
\(P_{M_g}\) is full-dimensional and
\[
\begin{aligned}
 \cl g&=N_{P_{M_g}}\bigl(F_g(M_g)\bigr),\\
 \tf g&=\{u\in\weightspace:F_u(M_g)=F_g(M_g)\}\\
      &=\relint N_{P_{M_g}}\bigl(F_g(M_g)\bigr).
\end{aligned}
\]
The face \(F_g(M_g)\) is a translated parallelotope of dimension
\(n-r\). A real TF class is the locus exposing a prescribed
nonempty face of one submodule polytope if and only if it contains
a rational weight.
}

\newcommand{\CanonicalConeStatement}{%
Suppose that \(k\) is algebraically closed. For
\(g\in K_0(\projA)\), the cone \(\ccan(g)\) is the closed normal
cone of a nonempty face of a submodule polytope if and only if
\[
 \ccan(g)=\cl g.
\]
When equality holds, the cone is realized by
\(N_{P_{M_g}}(F_g(M_g))\).
}

\title[TF equivalence and decompositions]{A decomposition theory for TF equivalence}
\author{Jindong Yan}
\author{Shenglin Zhu}
\address{School of Mathematical Sciences, Fudan University, Shanghai 200433, China}
\email[Jindong Yan]{22110180048@m.fudan.edu.cn}
\email[Shenglin Zhu]{mazhusl@fudan.edu.cn}
\subjclass[2020]{16G10, 16G20, 18E40, 52B20}
\keywords{TF equivalence, canonical decomposition, numerical torsion pairs,
submodule polytopes, normal cones}
\date{}

\begin{document}

\begin{abstract}
Inspired by the counterexample of TF-cone conjecture, we study the decomposition
theory on TF equivalence. For every finite-dimensional algebra \(A\), we define TF compatiblity
and construct a decomposition on any weight \(g\in K_0(\projA)_\R\) determined by its numerical
torsion pairs. The associated compatible decomposition is unique and indecompsable weights
are linear-independent. Thus \(\cl g\) is a simplicial polyhedral cone, which answers a question of
Asai and Iyama.

For each weight \(g\in K_0(\projA)\), we construct \(M_g\in\modA\), such that \(\cl g\) equals to a
normal fan of a face of \(P_{M_g}\), where \(P_{M_g}\) is the submodule polytope of \(M_g\). Additionally, over
an algebraically closed field, we prove that a canonical cone is a normal cone of a submodule
polytope precisely when it equals the corresponding TF closure, with the counterexample of
TF-cone conjecture, it gives an counterexample to an enhanced Fei's conjecutre.
\end{abstract}

\maketitle
\enlargethispage{2pt}
\setcounter{tocdepth}{1}

\section{Introduction}\label{sec:intro}

For a finite-dimensional algebra \(A\) over an algebraically closed field,
Derksen and Fei~\cite{DF} introduced the canonical decomposition of elements of
\(K_0(\projA)\) through general projective presentations.
Asai~\cite{Asai} introduced TF equivalence on \(K_0(\projA)_\R\) by identifying
weights that induce the same semistable torsion pairs.
The relation between canonical decompositions and TF equivalence classes
was subsequently studied by Asai and Iyama~\cite{AI}.

For \(g\in K_0(\projA)\), let \(\operatorname{ind}(g)\) denote the
set of distinct summands in its canonical decomposition. Asai and Iyama~\cite[Theorem~1.1]{AI}
proved the inclusion
\[
 \relint\cone\bigl(\operatorname{ind}(g)\bigr)\subseteq\tf g.
\]
However, in~\cite{YZ}, we constructed an algebra \(A\) and a nonzero
integral weight \(g\) such that
\[
 \operatorname{ind}(mg)=\{mg\}\quad\text{for every }m\in \mathbb{Z}_{>0},
 \qquad \dim\tf g=2.
\]
Therefore we have the strict inclusion
\[
 \cone\left(\bigcup_{m\geq1}\operatorname{ind}(mg)\right)
 =\Rn g\subsetneq\cl g.
\]
Thus canonical summands of all positive multiples need not generate the
TF closure.

Motivated by this example, we develop a decomposition theory on
\(K_0(\projA)_\R\) by studying the closures of TF equivalence classes.

Unless a stronger hypothesis is specified, let \(A\) be a finite-dimensional
basic algebra over a field \(k\), let \(\modA\) be the category of
finite-dimensional left \(A\)-modules, and let \(n\) be the number of
isomorphism classes of simple modules.

\subsection{Canonical decompositions of representations and presentations}
\ 

Assume in this subsection that \(k\) is algebraically closed. For an
acyclic quiver over \(k\), the representation space of a fixed dimension
vector is an affine space. One can therefore ask which direct-sum
decomposition occurs on a dense Zariski-open subset. The canonical
decomposition of Kac~\cite{KacI,KacII} answers this question at the level of dimension vectors.
On an open dense subset of the representation space of a fixed dimension
vector, the dimension vectors of the indecomposable direct summands,
counted with multiplicity, are constant. These dimension vectors form
the canonical decomposition. Schofield~\cite{Schofield} gave a recursive
algorithm for computing the canonical decomposition in terms of the
Euler form.

A module variety can
have several irreducible components, so generic decomposition must either
be attached to a chosen component, as in the work of Crawley-Boevey and
Schr\"oer~\cite{CBSchroer}, or be formulated in a different parameter space.
For an object \(X\) of an exact or triangulated category \(\mathcal C\),
write \([X]_{\mathcal C}\) for its class in \(K_0(\mathcal C)\).
For \(M\in\modA\), we abbreviate \([M]_{\modA}\) to \([M]\).

Derksen and Fei~\cite{DF} use presentations between fixed projective
modules. For \(g\in K_0(\projA)\), choose projectives
\(P_-(g),P_+(g)\) with no common indecomposable summand and
\(g=[P_+(g)]_{\projA}-[P_-(g)]_{\projA}\). The presentation space
\[
 \operatorname{PHom}_A(g)=\Hom_A(P_-(g),P_+(g))
\]
is again an affine space. A presentation \(b\) is regarded as the two-term
complex \(D_b=(P_-(g)\xrightarrow{b}P_+(g))\), in degrees \(-1,0\).
For a general \(b\in\operatorname{PHom}_A(g)\), write
\[
 D_b\cong D_1\oplus\cdots\oplus D_r
\]
as a direct sum of indecomposable two-term complexes. If
\(D_i=(P_i^{-1}\longrightarrow P_i^0)\), set
\(g_i=[P_i^0]_{\projA}-[P_i^{-1}]_{\projA}\). The resulting decomposition
\[
 g=g_1+\cdots+g_r
\]
is the canonical decomposition of \(g\). Its summands, counted with
multiplicity, are independent of the choice of the general presentation
\(b\). A weight is generically indecomposable when a general presentation
of that weight is indecomposable.

The relevant compatibility test is the directed invariant
\[
 E_A(u,v)=
 \min_{\substack{b\in\operatorname{PHom}_A(u)\\
                 e\in\operatorname{PHom}_A(v)}}
 \dim_k\Hom_{K^b(\projA)}(D_b,D_e[1]).
\]
Here \(K^b(\projA)\) is the perfect derived category of \(A\).
For generically indecomposable weights \(g_1,\ldots,g_s\in K_0(\projA)\),
the decomposition \(g=g_1+\cdots+g_s\) is canonical if and only if
\[
 E_A(g_i,g_j)=0\qquad\text{for all }i\ne j.
\]
This criterion is due to Derksen and Fei~\cite[Theorem~4.4]{DF};
for arbitrary characteristic, see~\cite[Proposition~2.21(a)]{AI}.

\subsection{TF equivalence and submodule polytopes}\label{sec:intro_tf}
\ 

A weight is an additive function \(u\in\weightspace\). We call a weight
integral if it belongs to \(\weightlattice\), and rational if it belongs
to \(\weightlattice\otimes_\Z\Q\). For $M\in \modA$, we abbreviate \(u([M])\) to \(u(M)\).
The projective-module pairing
\(([P]_{\projA},[M])\mapsto\dim_k\Hom_A(P,M)\) identifies \(K_0(\projA)_\R\)
with \(\weightspace\).

For $M \in \modA$, we call it $u$-semistable when
\(u(M)=0\) and \(u(N)\leq0\) for every submodule \(N\subseteq M\), and call it \(u\)-stable if it is nonzero, \(u(M)=0\), and \(u(N)<0\) for
every nonzero proper submodule. When \(k\) is algebraically closed and
\(u\) is integral, the numerical criterion of King~\cite{King} connects this condition
with the construction of moduli spaces. Applying the same
strict and weak inequalities to all submodules and quotients gives the
numerical torsion classes
\[
\begin{aligned}
 \T_u&=\{M:u(Q)>0\text{ for every nonzero quotient }Q\text{ of }M\},\\
 \Tb_u&=\{M:u(Q)\geq0\text{ for every quotient }Q\text{ of }M\},\\
 \F_u&=\{M:u(N)<0\text{ for every nonzero submodule }N\text{ of }M\},\\
 \Fb_u&=\{M:u(N)\leq0\text{ for every submodule }N\text{ of }M\}.
\end{aligned}
\]
The pairs \((\T_u,\Fb_u)\) and \((\Tb_u,\F_u)\) are torsion pairs,
and the category of semistable modules is \(\W_u=\Tb_u\cap\Fb_u\);
see~\cite[Proposition~3.1]{BKT}. Following Asai~\cite{Asai}, two weights
are TF equivalent when both their numerical torsion classes agree.
We denote the equivalence class of \(u\) by \(\tf u\) and its closure by
\(\cl u\). Closures are taken in the real weight space, and the dimension
of a TF class means the dimension of its real linear span.

For a two-term complex \(U=(U^{-1}\longrightarrow U^0)\) of
projective modules, put
\[
 [U]_{\projA}=[U^0]_{\projA}-[U^{-1}]_{\projA}
 \in K_0(\projA).
\]
Two-term silting theory supplies a class of examples in which
indecomposable summands already determine the TF class. If
\(U=\bigoplus_{i=1}^rU_i\) is a basic two-term presilting complex, so
its summands are pairwise nonisomorphic and
\(\Hom_{K^b(\projA)}(U,U[1])=0\), then
\[
 \tf{[U]_{\projA}}=\sum_{i=1}^r\Rp[U_i]_{\projA}.
\]
The full-dimensional TF classes arise from two-term silting
complexes, for the detail, see ~\cite{AIR,Asai}. Outside this setting there need not be a
presilting object supplying the rays. Asai and Iyama~\cite[Problem~1.1]{AInew} ask
whether the closure of every TF class is polyhedral and simplicial,
and whether the class is open in its closure.
Simpliciality ensures uniqueness of decomposition along the extreme rays.

For a module \(M \in \modA\), put
\[
 P_M=\conv\{[N]:N\subseteq M\}\subseteq K_0(\modA)_\R,
 \qquad f_M(u)=\max_{x\in P_M}u(x),
\]
and let \(F_u(M)=\{x\in P_M:u(x)=f_M(u)\}\) be the exposed face.

For a polytope \(P\), denote by \(F_u(P)\) its face exposed by \(u\).
For a nonempty face \(F\), the closed outer normal cone \(N_P(F)\)
consists of the weights maximized at every point of \(F\). Its relative
interior is the locus exposing exactly \(F\). The function \(f_M\) is the
tropical \(F\)-polynomial of Fei~\cite{Fei}. Asai and Iyama~\cite[Theorem~1.7]{AInew} identify the
closures of the fixed-module \(M\)-TF classes with the normal cones of
\(P_M\). 

This raises a finiteness problem for
global TF equivalence. 
For a given TF equivalence class $[g]_{\operatorname{TF}}$, can we find a module $M_g \in \modA$ and a face of $P_{M_g}$ , such that $$[g]_{\operatorname{TF}}=N_{M_g}(F) ?$$

On the other hand, for a basic algebra over an algebraically closed field of characteristic
zero, Fei~\cite{Fei} calls a weight normal when it is an outer facet-normal direction
of some submodule polytope. In Question~5.5, he asks whether every
generically indecomposable weight is normal. A negative instance is
already given by Asai and Iyama~\cite{AI} in Example~5.9(e) and the discussion
preceding it.

For the comparison with canonical decompositions, assume that \(k\) is
algebraically closed and, for \(g\in K_0(\projA)\), put
\[
 \ccan(g)=\cone\left(\bigcup_{m\geq1}\operatorname{ind}(mg)\right).
\]
This leads to a further question. For which \(g\) do there exist a
finite-dimensional \(A\)-module \(M\) and a nonempty face \(F\) of its
submodule polytope \(P_M\) such that
\[
 \ccan(g)=N_{P_M}(F)?
\]

\subsection{Decomposition on TF equivalence and the main results}
\ 

For a weight \(u\), let \(I_A(u)=[\T_u,\Tb_u]\) be the interval in
the lattice of torsion classes. We call \(u,v\) TF compatible, and write
\(u\bowtie v\), when these intervals meet. Equivalently,
\[
 \T_u\subseteq\Tb_v
 \qquad\text{and}\qquad
 \T_v\subseteq\Tb_u.
\]
A nonzero weight \(a\) is a TF indecomposable if for any compatible 
decomposition \(a=u+v\), we have
\[
 u,v\in\Rn a.
\]
An integral TF indecomposable vector is a primitive integral weight
that is TF indecomposable.

Theorem~\ref{main:real} answers a question of Asai and Iyama in \cite[Problem~1.1]{AInew}

\begin{mainthm}[Theorem~\ref{thm:tf_decomposition}]\label{main:real}\label{main:int}
\TFDecompositionStatement
\end{mainthm}

For weights \(u,v\), TF compatibility is characterized by additivity
of submodule support functions,
\[
 u\bowtie v\quad\Longleftrightarrow\quad
 f_M(u+v)=f_M(u)+f_M(v)\quad\text{for every }M\in\modA;
\]
see Proposition~\ref{prop:compat}. Similarly, equality of exposed faces
characterizes TF equivalence by Lemma~\ref{lem:closure},
\[
 \tf g=\bigcap_{M\in\modA}
 \{u\in\weightspace:F_u(M)=F_g(M)\}.
\]
Using the integral decomposition in Theorem~\ref{main:int}(b), we show
that, for integral \(g\), a single module \(M_g\) suffices to determine
this intersection. The following theorem constructs such a module and
realizes \(\cl g\) as a normal cone of \(P_{M_g}\).

\begin{mainthm}[Theorem~\ref{thm:exact_detector}]\label{main:newton}
\FiniteRealizationStatement
\end{mainthm}

The exposed-face dimension has the exact bound
\[
 \max_{M\in\modA}\dim F_g(M)=n-\dim\cl g
 \qquad(g\in\weightlattice).
\]
Consequently, for nonzero
integral \(g\),
\[
\begin{aligned}
 &g\text{ is an outer facet normal of a full-dimensional}\\
 &\text{submodule polytope}
 \quad\Longleftrightarrow\quad\dim\cl g=1.
\end{aligned}
\]
For primitive \(g\), these conditions are equivalent to integral
TF indecomposability.

The following criterion answers the realization question in
Subsection~\ref{sec:intro_tf}.

\begin{mainthm}[Theorem~\ref{thm:canonical}]\label{main:canonical}
\CanonicalConeStatement
\end{mainthm}

\subsection{organization}
\ 

Section~\ref{sec:prelim} establishes the criteria involving numerical
torsion pairs and submodule polytopes used throughout the paper.
Section~\ref{sec:decomposition} proves the real and integral decomposition
theorems. Section~\ref{sec:finite} realizes integral TF classes by submodule
polytopes, characterizes facet-normal weights, and proves the normal-cone
criterion for canonical cones. Appendix~\ref{app:boundary} constructs
a two-dimensional TF class containing the nonzero points of both boundary
rays of its closure and applies this example to the face-pair question
for heart fans in~\cite[Remark~3.13]{BPPW}.

\section{Preliminaries}\label{sec:prelim}\label{sec:pre}

\subsection{Grothendieck groups and their pairing}\label{sec:pairing}
\ 

Choose representatives \(S_1,\ldots,S_n\) of the isomorphism classes of
simple \(A\)-modules, and let \(P_i\) be the projective cover of \(S_i\).
The relations in \(K_0(\modA)\) come from short exact sequences, whereas
those in \(K_0(\projA)\) come from direct sums. Short exact sequences
of projectives split. The Jordan--H\"older and Krull--Schmidt theorems
therefore give
\[
 K_0(\modA)=\bigoplus_{i=1}^n\Z[S_i],
 \qquad
 K_0(\projA)=\bigoplus_{i=1}^n\Z[P_i]_{\projA}.
\]
If \([M:S_i]\) denotes the composition multiplicity of \(S_i\) in \(M\),
then
\[
 [M]=\sum_{i=1}^n[M:S_i][S_i],
 \qquad
 \ell(M)=\sum_{i=1}^n[M:S_i].
\]
In particular, a nonzero module has a nonzero class with nonnegative
coordinates in the simple basis.

Since \(\Hom_A(P,-)\) is exact for projective \(P\), the rule
\[
 K_0(\projA)\times K_0(\modA)\longrightarrow\Z,
 \qquad
 ([P]_{\projA},[M])\longmapsto\dim_k\Hom_A(P,M)
\]
defines a bilinear pairing. Every map \(P_i\to S_j\) factors through
the top \(S_i\) of \(P_i\). Thus
\[
 \dim_k\Hom_A(P_i,S_j)=\delta_{ij}d_i,
 \qquad d_i=\dim_k\operatorname{End}_A(S_i).
\]
Its matrix in the chosen bases is diagonal with positive integral
entries. Consequently it induces an embedding
\[
 K_0(\projA)\hookrightarrow\Hom_{\Z}(K_0(\modA),\Z)
\]
whose image has index \(\prod_i d_i\), and an isomorphism
\[
 K_0(\projA)_{\R}
 \xrightarrow{\ \sim\ }\Hom_{\Z}(K_0(\modA),\R).
\]
The integral embedding is an isomorphism precisely when
\(\operatorname{End}_A(S_i)=k\) for every \(i\), as happens over an
algebraically closed field. Over an arbitrary field its image can be
a proper sublattice of the full dual used in our integral statements.

\subsection{Torsion pairs and semistable categories}
\ 

All subcategories in this subsection are full and closed under
isomorphisms. For subcategories \(\mathcal U,\mathcal V\) of an
abelian category \(\mathcal A\), their extension product
\(\mathcal U*\mathcal V\)
consists of the objects \(M\) occurring in a short exact sequence
\[
 0\longrightarrow U\longrightarrow M\longrightarrow V
 \longrightarrow0,
 \qquad U\in\mathcal U,\quad V\in\mathcal V.
\]
A full subcategory \(\mathcal C\) is extension closed when
\(\mathcal C*\mathcal C\subseteq\mathcal C\). Its extension closure is
the smallest full subcategory containing \(\mathcal C\) and zero and
closed under extensions and isomorphisms.

A torsion class is a full subcategory containing zero and closed under
isomorphisms, quotients and extensions. For a full subcategory
\(\mathcal U\subseteq\mathcal A\), set
\[
 \begin{aligned}
 \mathcal U^\perp
 &=\{Y\in\mathcal A:
       \Hom_{\mathcal A}(X,Y)=0\text{ for all }X\in\mathcal U\},\\
 {}^\perp\mathcal U
 &=\{X\in\mathcal A:
       \Hom_{\mathcal A}(X,Y)=0\text{ for all }Y\in\mathcal U\}.
 \end{aligned}
\]
A torsion pair \((\mathcal U,\mathcal V)\) satisfies
\(\Hom_{\mathcal A}(\mathcal U,\mathcal V)=0\) and
\(\mathcal U*\mathcal V=\mathcal A\). Applying its short exact
sequence to an object of either orthogonal gives
\[
             \mathcal U={}^\perp\mathcal V,
             \qquad \mathcal V=\mathcal U^\perp.
\]

Every torsion class \(\mathcal U\) in \(\modA\) belongs to a torsion
pair \((\mathcal U,\mathcal U^\perp)\). To see this, for \(M\in\modA\), choose a submodule of $M$ with maximal length in $\mathcal{U}$, denote it by $T$. Since $\mathcal{U}$ is extension closed, maximality of $T$ implies
that \(M/T\) has no nonzero submodule in \(\mathcal U\), and
quotient closure of $\mathcal{U}$ then gives \(M/T\in\mathcal U^\perp\). Hence
\[
 \modA=\mathcal U*\mathcal U^\perp,
\]
so \((\mathcal U,\mathcal U^\perp)\) is a torsion pair.
Every submodule of \(M\) in $\mathcal{U}$ maps trivially to \(M/T\),
so \(T\) is the largest such submodule, denoted \(t_{\mathcal U}M\).

Arbitrary intersections of torsion classes are torsion classes.
They form a lattice under inclusion, with intersection as meet and
with \(\bigvee_i\mathcal U_i\) the smallest torsion class containing
every \(\mathcal U_i\).

For a nonzero module \(M\), its semistability wall is
\[
 \Theta_M
 =\{u\in\Hom_{\Z}(K_0(\modA),\R):M\in\W_u\}.
\]
The finitely many submodule classes of \(M\) give integral homogeneous
inequalities defining \(\Theta_M\), together with \(u(M)=0\).
Thus \(\Theta_M\) is a rational polyhedral cone contained in
\([M]^\perp\).

\begin{lem}[{\cite[Proposition~2.8]{AInew}}]\label{lem:wide_stable}
For every real weight \(u\), the subcategory \(\W_u\) is wide in
\(\modA\), that is closed under extensions and under
kernels and cokernels of morphisms between its objects. It is an
abelian length category whose simple objects are precisely the
\(u\)-stable modules.
\end{lem}
The set of simple objects of \(\W_u\) need not be finite. Moreover,
\(\W_u\) can be unclosed under submodule in $\modA$, so \(\W_u\) need not be a Serre subcategory of \(\modA\).
Example~\ref{ex:one_arrow} exhibits this distinction.

\subsection{Submodule polytopes and maximizing submodules}
\ 

We recall the following standard properties of normal cones;
For the detail, see Ziegler~\cite[Sections~2.3 and~7.1]{Ziegler} and Baumann--Kamnitzer--Tingley~\cite{BKT}.

\begin{lem}[{\cite[Sections~2.3 and~7.1]{Ziegler}}]
\label{lem:normal_face}
Let \(P\subseteq K_0(\modA)_{\mathbb R}\) be a polytope
and \(F\) a nonempty face of \(P\). Then
\[
 \dim N_P(F)=n-\dim F,
 \qquad
 \operatorname{relint}N_P(F)=\{u:F_u(P)=F\}.
\]
\end{lem}

\begin{lem}[{\cite[Proposition~3.2]{BKT}}]
\label{lem:max}
Let \(M\in\modA\) and let \(u\) be a real weight. Put
\[
 T^-=t_{\T_u}M,
 \qquad
 T^+=t_{\Tb_u}M.
\]
For a submodule \(N\subseteq M\), the following conditions
are equivalent.
\begin{enumerate}
\item[(i)] \(u(N)=f_M(u)\).
\item[(ii)] \(N\in\Tb_u\) and \(M/N\in\Fb_u\).
\item[(iii)] \(T^-\subseteq N\subseteq T^+\)
and \(N/T^-\in\W_u\).
\end{enumerate}
In particular, \(T^-\) and \(T^+\) are respectively the
least and greatest submodules maximizing \(u\).
\end{lem}

To study TF equivalence through a fixed module \(M\), Asai and
Iyama~\cite[Definition~3.1]{AInew} introduced \(M\)-TF equivalence.
Two real weights \(u,v\) are \(M\)-TF equivalent if
\[
 t_{\T_u}M=t_{\T_v}M,
 \qquad
 t_{\Tb_u}M=t_{\Tb_v}M,
\]
and the common quotient \(t_{\Tb_u}M/t_{\T_u}M\) has the same
set of isomorphism classes of composition factors in \(\W_u\)
and \(\W_v\). Denote the \(M\)-TF equivalence class of \(u\)
by \([u]_M\).

Asai and Iyama~\cite[Lemma~3.20]{AInew} proved that
\[
\begin{aligned}
 [u]_M
 &=\{v\in\weightspace\mid F_v(M)=F_u(M)\}\\
 &=\relint N_{P_M}\bigl(F_u(M)\bigr),\\
 \overline{[u]_M}
 &=N_{P_M}\bigl(F_u(M)\bigr).
\end{aligned}
\]
Thus the closures of the \(M\)-TF classes form the normal fan
of \(P_M\).

The face \(F_u(M)\) admits a description in terms of the
semistable quotient \(W=T^+/T^-\), where \(T^-,T^+\) are as
in Lemma~\ref{lem:max}. Let
\(\iota:\W_u\hookrightarrow\modA\) be the exact inclusion functor.
The induced linear map is given by
\[
 K_0(\iota)_{\R}\colon
 K_0(\W_u)_{\R}\longrightarrow K_0(\modA)_{\R},
 \qquad [Z]_{\W_u}\longmapsto[Z].
\]
Let
\[
 P_W^{\W_u}
 =\conv\bigl\{[Z]_{\W_u}\mid Z\hookrightarrow W
   \text{ is a subobject in }\W_u\bigr\}
 \subseteq K_0(\W_u)_{\R}.
\]
Baumann--Kamnitzer--Tingley~\cite[Corollary~3.3]{BKT} give
\begin{equation}\label{eq:bkt_semistable_face}
 F_u(M)
 =[T^-]+K_0(\iota)_{\R}\bigl(P_W^{\W_u}\bigr).
\end{equation}

For $X, Y \in \modA$ and \(N\subseteq X\oplus Y\), projection to \(Y\) yields
\[
 [N]=[N\cap X]+[\operatorname{im}(N\to Y)].
\]
Hence every generating point of \(P_{X\oplus Y}\) belongs to
\(P_X+P_Y\). Conversely, a submodule of \(X\) and a submodule of
\(Y\) have a direct sum inside \(X\oplus Y\), so taking convex
hulls gives the reverse inclusion. Maximizing a linear functional
on this Minkowski sum now gives
\begin{equation}\label{eq:submodule_minkowski}
 \begin{aligned}
 P_{X\oplus Y}&=P_X+P_Y,\\
 F_u(X\oplus Y)&=F_u(X)+F_u(Y),&
 f_{X\oplus Y}(u)&=f_X(u)+f_Y(u).
 \end{aligned}
\end{equation}
Applying Lemma~\ref{lem:max} to the submodules \(M\) and \(0\)
gives the equivalences
\begin{equation}\label{eq:face_endpoint_tests}
 \begin{aligned}
 [M]\in F_u(M)&\quad\Longleftrightarrow\quad M\in\Tb_u,\\
 0\in F_u(M)&\quad\Longleftrightarrow\quad M\in\Fb_u.
 \end{aligned}
\end{equation}

\begin{ex}\label{ex:one_arrow}
Let \(A=k(1\to2)\) and \(E=(k\xrightarrow{1}k)\).
The only submodules of \(E\) are \(0,S_2,E\). In the simple basis
and its dual coordinates \((x,y)=(u(S_1),u(S_2))\),
\[
 P_E=\conv\{(0,0),(0,1),(1,1)\},
 \qquad f_E(x,y)=\max\{0,y,x+y\}.
\]
Thus \(\Theta_E\) is the ray \(x+y=0,\ y\leq0\).
For \(u=(1,0)\) and \(v=(0,-1)\), one has
\[
 F_u(E)=\{[E]\},\qquad F_v(E)=\{0\},\qquad
 f_E(u)+f_E(v)=1>0=f_E(u+v).
\]
On the other hand,
\(f_{S_1}(x,y)=\max\{0,x\}\) and
\(f_{S_2}(x,y)=\max\{0,y\}\) are both additive on this pair.
Thus the equalities \(f_S(u+v)=f_S(u)+f_S(v)\) for all simple
modules \(S\) do not imply the same equality for every module.
At \(u+v=(1,-1)\), the module \(E\) is stable and its submodule
\(S_2\) is not semistable. Hence \(\W_{u+v}\) is not a Serre
subcategory of \(\modA\).
\end{ex}

\subsection{Compatibility, additivity and TF closures}
\ 

The following proposition characterizes TF compatibility by
additivity of the functions \(f_M\).

\begin{prop}\label{prop:compat}
Let \(u_1,\ldots,u_s\) be real weights, where \(s\geq1\).
The following conditions are equivalent.
\begin{enumerate}
\item[(i)]
The weights \(u_1,\ldots,u_s\) are pairwise TF compatible.

\item[(ii)]
For every \(M\in\modA\),
\[
 \bigcap_{i=1}^s F_{u_i}(M)\ne\varnothing.
\]

\item[(iii)]
For every \(M\in\modA\),
\[
 f_M\Bigl(\sum_{i=1}^s u_i\Bigr)
 =\sum_{i=1}^s f_M(u_i).
\]
\end{enumerate}
When these conditions hold, for every \(M\in\modA\) and
all \(c_1,\ldots,c_s>0\),
\begin{equation}\label{eq:facesum}
 \begin{aligned}
 f_M\Bigl(\sum_{i=1}^s c_i u_i\Bigr)
 &=\sum_{i=1}^s c_i f_M(u_i),\\
 F_{\sum_{i=1}^s c_i u_i}(M)
 &=\bigcap_{i=1}^s F_{u_i}(M).
 \end{aligned}
\end{equation}
\end{prop}

\begin{proof}
Suppose \textup{(i)} holds and put
\(\mathcal U=\bigvee_i\T_{u_i}\).
Since \(\T_{u_i}\subseteq\Tb_{u_j}\) for all \(i,j\),
\[
 \T_{u_i}\subseteq\mathcal U\subseteq\Tb_{u_i}
 \qquad(1\leq i\leq s).
\]
For any \(M\in\modA\), let \(N=t_{\mathcal U}M\).
Then
\[
 N\in\mathcal U\subseteq\Tb_{u_i},
 \qquad
 M/N\in\mathcal U^\perp
 \subseteq\T_{u_i}^\perp=\Fb_{u_i}.
\]
Lemma~\ref{lem:max} gives
\([N]\in F_{u_i}(M)\) for every \(i\), proving \textup{(ii)}.

Conversely, suppose \textup{(i)} fails.
Choose \(i,j\) and
\(X\in\T_{u_i}\setminus\Tb_{u_j}\).
The torsion quotient
\[
 Y=X/t_{\Tb_{u_j}}X
\]
is nonzero and belongs to \(\T_{u_i}\cap\F_{u_j}\).
For every proper submodule \(L\subsetneq Y\),
\[
 u_i(Y)-u_i(L)=u_i(Y/L)>0,
\]
whereas \(u_j(L)<0\) for every nonzero submodule
\(L\subseteq Y\).
Hence
\[
 F_{u_i}(Y)=\{[Y]\},
 \qquad
 F_{u_j}(Y)=\{0\}.
\]
Since \([Y]\ne0\), these faces are disjoint, contradicting
\textup{(ii)}.
Thus \textup{(i)} and \textup{(ii)} are equivalent.

For a fixed \(M\in\modA\), every \(x\in P_M\) and all
\(c_1,\ldots,c_s>0\) satisfy
\[
 \sum_i c_i f_M(u_i)
 -\Bigl(\sum_i c_i u_i\Bigr)(x)
 =
 \sum_i c_i\bigl(f_M(u_i)-u_i(x)\bigr)
 \geq0.
\]
Equality holds precisely when
\(x\in\bigcap_iF_{u_i}(M)\).
Taking \(c_i=1\) and using attainment of the maximum on
\(P_M\) proves
\textup{(ii)}\(\Longleftrightarrow\)\textup{(iii)}.
When the intersection is nonempty, the same identity shows
that the maximum of \(\sum_i c_i u_i\) on \(P_M\) is
\(\sum_i c_i f_M(u_i)\) and is attained precisely on that
intersection.
This proves both equalities in~\eqref{eq:facesum}.
\end{proof}

With following lemma, we can describe TF equivalence and TF closures by exposed faces.

\begin{lem}\label{lem:closure}
For real weights \(g,v\),
\[
 v\in\tf g
 \quad\Longleftrightarrow\quad
 F_g(M)=F_v(M)
 \text{ for every }M\in\modA.
\]
Moreover,
\[
 \begin{aligned}
 v\in\cl g
 &\quad\Longleftrightarrow\quad
 F_g(M)\subseteq F_v(M)
 \text{ for every }M\in\modA\\
 &\quad\Longleftrightarrow\quad
 \Tb_g\subseteq\Tb_v
 \text{ and }\Fb_g\subseteq\Fb_v\\
 &\quad\Longleftrightarrow\quad
 I_A(g)\subseteq I_A(v).
 \end{aligned}
\]
In particular,
\begin{equation}\label{eq:closure_normal_intersection}
 \cl g
 =\bigcap_{M\in\modA}N_{P_M}\bigl(F_g(M)\bigr).
\end{equation}
Any two weights in \(\cl g\) are TF compatible.
If \(x\in\cl g\) and
\[
 x=\sum_{i=1}^s c_i u_i,
\]
where \(c_i>0\) and the \(u_i\) are pairwise TF compatible, then
\[
 u_i\in\cl x\subseteq\cl g
 \qquad(1\leq i\leq s).
\]
\end{lem}

\begin{proof}
Suppose that \(F_g(M)\subseteq F_v(M)\) for every \(M\in\modA\).
By the endpoint criteria~\eqref{eq:face_endpoint_tests},
\[
 \begin{aligned}
 M\in\Tb_g
 &\Longrightarrow [M]\in F_g(M)\subseteq F_v(M)
 \Longrightarrow M\in\Tb_v,\\
 M\in\Fb_g
 &\Longrightarrow 0\in F_g(M)\subseteq F_v(M)
 \Longrightarrow M\in\Fb_v.
 \end{aligned}
\]
Conversely, suppose that these two inclusions of subcategories
hold. For any \(N\subseteq M\), Lemma~\ref{lem:max} gives
\[
 \begin{aligned}
 g(N)=f_M(g)
 &\Longrightarrow
 N\in\Tb_g\subseteq\Tb_v,
 \quad M/N\in\Fb_g\subseteq\Fb_v\\
 &\Longrightarrow v(N)=f_M(v).
 \end{aligned}
\]
Taking convex hulls yields
\[
 F_g(M)
 =
 \operatorname{conv}
 \{[N]\mid N\subseteq M,\ g(N)=f_M(g)\}
 \subseteq F_v(M).
\]
Moreover, the torsion-pair identities give
\[
 \Fb_g\subseteq\Fb_v
 \quad\Longleftrightarrow\quad
 \T_v\subseteq\T_g.
\]
Thus these conditions are equivalent to
\(I_A(g)\subseteq I_A(v)\).
Applying the equivalences in both directions proves
\[
 v\in\tf g
 \quad\Longleftrightarrow\quad
 F_g(M)=F_v(M)
 \quad\text{for every }M\in\modA.
\]

Each normal cone \(N_{P_M}(F_g(M))\) is closed and contains
\(\tf g\). Hence
\[
 \cl g
 \subseteq
 \bigcap_{M\in\modA}N_{P_M}(F_g(M)).
\]
Conversely, let \(v\) belong to the intersection on the right.
Then \(F_g(M)\subseteq F_v(M)\) for every \(M\), so
Proposition~\ref{prop:compat} implies that \(g,v\) are
TF compatible.
For every \(\varepsilon>0\) and \(M\in\modA\),
equation~\eqref{eq:facesum} gives
\[
 F_{v+\varepsilon g}(M)
 =
 F_v(M)\cap F_g(M)
 =
 F_g(M).
\]
The TF-equivalence criterion therefore yields
\(v+\varepsilon g\in\tf g\).
Letting \(\varepsilon\to0\) gives \(v\in\cl g\).
This proves the closure equivalences and
\eqref{eq:closure_normal_intersection};
see also Asai~\cite[Lemma~2.16]{Asai}.

If \(u,v\in\cl g\), then for every \(M\in\modA\),
\[
 \varnothing\ne F_g(M)
 \subseteq F_u(M)\cap F_v(M).
\]
Proposition~\ref{prop:compat} implies that \(u,v\) are
TF compatible.

Finally, let \(x\in\cl g\) and \(x=\sum_i c_i u_i\)
be as in the statement.
For every \(M\in\modA\), equation~\eqref{eq:facesum} gives
\[
 F_x(M)
 =
 \bigcap_iF_{u_i}(M)
 \subseteq F_{u_i}(M).
\]
The closure criterion implies \(u_i\in\cl x\) for every \(i\).
If \(y\in\cl x\), then for every \(M\in\modA\),
\[
 F_g(M)\subseteq F_x(M)\subseteq F_y(M).
\]
Applying the same criterion gives \(y\in\cl g\), and hence
\[
 \cl x\subseteq\cl g. \qedhere
\]
\end{proof}

Equation~\eqref{eq:closure_normal_intersection} shows that
each TF closure is a closed convex cone.
The TF class itself is convex as well.
Indeed, weights in the same TF class expose the same face of
every submodule polytope.
Proposition~\ref{prop:compat} and Lemma~\ref{lem:closure}
then show that every positive convex combination remains
in that class.

For \(g=\sum_{i=1}^s c_i u_i\), where \(c_i>0\) and the
\(u_i\) are pairwise TF compatible, one has
\begin{equation}\label{eq:compatible_sum_categories}
 \begin{aligned}
 \Tb_g&=\bigcap_i\Tb_{u_i},
 &
 \Fb_g&=\bigcap_i\Fb_{u_i},\\
 \T_g&=\bigvee_i\T_{u_i},
 &
 I_A(g)&=\bigcap_i I_A(u_i),\\
 \W_g&=\bigcap_i\W_{u_i}.
 \end{aligned}
\end{equation}
The first two identities follow from (2.3) and
\(F_g(M)=\bigcap_i F_{u_i}(M)\). The torsion-pair identities give
\[
\mathcal T_g
=
{}^{\perp}\overline{\mathcal F}_g
=
{}^{\perp}\left(\bigcap_i\mathcal T_{u_i}^{\perp}\right)
=
\bigvee_i\mathcal T_{u_i}.
\]
The identities for \(I_A(g)\) and \(\mathcal W_g\) then follow
from their definitions.
Taking left orthogonals gives
\[
\mathcal U
={}^{\perp}(\mathcal U^{\perp})
={}^{\perp}\overline{\mathcal F}_g
=\mathcal T_g.
\]
Consequently,
\[
\bigcap_i I_A(u_i)
=
\left[
\bigvee_i \mathcal T_{u_i},
\bigcap_i \overline{\mathcal T}_{u_i}
\right]
=
[\mathcal T_g,\overline{\mathcal T}_g]
=
I_A(g).
\]
Moreover,
\[
\mathcal W_g
=
\overline{\mathcal T}_g\cap\overline{\mathcal F}_g
=
\left(\bigcap_i\overline{\mathcal T}_{u_i}\right)
\cap
\left(\bigcap_i\overline{\mathcal F}_{u_i}\right)
=
\bigcap_i\mathcal W_{u_i}.
\]
\section{TF decomposition via tilted quotients}\label{sec:decomposition}

\subsection{Positive additive functions and tilted quotients}
\ 

\label{subsec:tilted_positive}

An ordered real vector space is a pair \((V,\le)\), where \(V\)
is a real vector space and \(\le\) is a partial order satisfying
\[
 \begin{aligned}
 x\le y&\Longrightarrow x+z\le y+z
 &&(z\in V),\\
 x\le y&\Longrightarrow \lambda x\le\lambda y
 &&(\lambda\in\R_{\ge0}).
 \end{aligned}
\]
Its positive cone is
\[
 V_+=\{x\in V\mid 0\le x\}.
\]
It is called a vector lattice if every pair \(x,y\in V\) has
a greatest lower bound \(x\wedge y\) and a least upper bound
\(x\vee y\).

\begin{lem}[Yudin; N\'emeth~{\cite[Corollary~14]{Nemeth}}]
\label{lem:yudin}
Let \((V,\le)\) be a finite-dimensional real vector lattice,
and put \(r=\dim_\R V\). If its positive cone \(V_+\) is closed
in the usual topology of \(V\), then \(V\) has a basis
\(e_1,\ldots,e_r\) such that
\[
 V_+=\sum_{i=1}^r\Rn e_i.
\]
\end{lem}

Let \(\B\) be an essentially small abelian category. Define
\[
 \begin{aligned}
 \Pos(\B)
 &=
 \bigl\{
 f\in\Hom_\Z(K_0(\B),\R)
 \mid f(M)\ge0\text{ for every }M\in\B
 \bigr\},\\
 \Pos_{>0}(\B)
 &=
 \bigl\{
 f\in\Hom_\Z(K_0(\B),\R)
 \mid f(M)>0\text{ for every }0\ne M\in\B
 \bigr\},
 \end{aligned}
\]
and put
\[
 U_\B=\Span_\R\Pos(\B).
\]
Equip \(\Hom_\Z(K_0(\B),\R)\) with the pointwise order
\[
 f\le h
 \quad\Longleftrightarrow\quad
 f(M)\le h(M)\quad\text{for every }M\in\B.
\]
The positive cone of \(U_\B\) for the induced order is
\(\Pos(\B)\).

\begin{lem}\label{lem:meet}
For \(f,h\in\Pos(\B)\), the formula
\begin{equation}\label{eq:filtration_meet}
 (f\wedge h)(M)=
 \inf_{0=M_0\subseteq M_1\subseteq\cdots\subseteq M_s=M}
 \sum_{j=1}^s
 \min\{f(M_j/M_{j-1}),h(M_j/M_{j-1})\}
\end{equation}
defines a nonnegative additive function and is their greatest
lower bound in \(\Hom_\Z(K_0(\B),\R)\). The infimum ranges over
all finite filtrations. Consequently, \(U_\B\) is a vector lattice.
\end{lem}

\begin{proof}
Let \(b(M)\) be the right-hand side of \eqref{eq:filtration_meet}.
The filtration \(0\subseteq M\) gives
\[
 0\le b(M)\le\min\{f(M),h(M)\}.
\]
Consider a short exact sequence
\(0\to X\to M\xrightarrow{p}Y\to0\).
For a finite filtration \((M_j)\), put
\(X_j=X\cap M_j\) and \(Y_j=p(M_j)\). The sequences
\[
 0\longrightarrow X_j/X_{j-1}
 \longrightarrow M_j/M_{j-1}
 \longrightarrow Y_j/Y_{j-1}\longrightarrow0
\]
are exact. Additivity of \(f,h\) gives
\[
 \begin{aligned}
 &\min\{f(M_j/M_{j-1}),h(M_j/M_{j-1})\}\\
 &\qquad\ge
 \min\{f(X_j/X_{j-1}),h(X_j/X_{j-1})\}
 +\min\{f(Y_j/Y_{j-1}),h(Y_j/Y_{j-1})\}.
 \end{aligned}
\]
Summing and taking the infimum yields \(b(M)\ge b(X)+b(Y)\).

Conversely, concatenating a filtration \((X_j)\) of \(X\) with
the inverse images of a filtration \((Y_k)\) of \(Y\) gives
\[
 \begin{aligned}
 b(M)\le{}&
 \sum_j\min\{f(X_j/X_{j-1}),h(X_j/X_{j-1})\}\\
 &+\sum_k\min\{f(Y_k/Y_{k-1}),h(Y_k/Y_{k-1})\}.
 \end{aligned}
\]
Taking the two infima yields \(b(M)\le b(X)+b(Y)\).
Thus \(b\in\Pos(\B)\) and \(b\le f,h\).

If \(a\in\Hom_\Z(K_0(\B),\R)\) satisfies \(a\le f,h\), then
for every finite filtration of \(M\),
\[
 a(M)=\sum_j a(M_j/M_{j-1})
 \le\sum_j\min\{f(M_j/M_{j-1}),h(M_j/M_{j-1})\}.
\]
Taking the infimum gives \(a\le b\). Hence \(b=f\wedge h\).

For \(x,y\in U_\B\), write \(x=f_1-f_2\) and \(y=h_1-h_2\)
with \(f_1,f_2,h_1,h_2\in\Pos(\B)\), and put \(t=f_2+h_2\).
Then \(x+t,y+t\in\Pos(\B)\). Translation invariance of the
order gives
\[
 x\wedge y=((x+t)\wedge(y+t))-t\in U_\B,
 \qquad
 x\vee y=-((-x)\wedge(-y))\in U_\B.
\]
Thus \(U_\B\) is a vector lattice.
\end{proof}

\begin{lem}\label{lem:lattice_rays}
Suppose that \(\dim_\R U_\B=r<\infty\). Then \(U_\B\) has
a basis \(\rho_1,\ldots,\rho_r\) such that
\[
 \Pos(\B)=\sum_{i=1}^r\Rn\rho_i.
\]
In particular, \(\Pos(\B)\) is a pointed simplicial cone.
\end{lem}

\begin{proof}
By Lemma~\ref{lem:meet}, \(U_\B\) is a vector lattice.
Since \(U_\B\) is finite-dimensional, the linear functional
\(f\mapsto f(M)\) is continuous for every \(M\in\B\). Hence
\[
 \Pos(\B)
 =\bigcap_{M\in\B}\{f\in U_\B\mid f(M)\ge0\}
\]
is closed in \(U_\B\). Lemma~\ref{lem:yudin} gives the required
basis, whose linear independence implies that \(\Pos(\B)\)
is pointed and simplicial.
\end{proof}

Fix \(\theta\in\weightspace\). The construction of Happel,
Reiten and Smal\o~\cite[Chapter~I, Proposition~2.1]{HRS}
applied to \((\Tb_\theta,\F_\theta)\) gives a bounded t-structure
on \(D^b(\modA)\) with heart
\[
 \Ht_\theta=\F_\theta[1]*\Tb_\theta,
\]
where \(*\) denotes the extension product in the derived category.
Writing \(H^i\) for standard cohomology, one has
\[
 X\in\Ht_\theta
 \quad\Longleftrightarrow\quad
 \begin{cases}
 H^{-1}(X)\in\F_\theta,\quad H^0(X)\in\Tb_\theta,\\
 H^i(X)=0\quad(i\ne-1,0).
 \end{cases}
\]
Standard truncation gives a short exact sequence in \(\Ht_\theta\)
\begin{equation}\label{eq:hrs}
 0\longrightarrow H^{-1}(X)[1]\longrightarrow X
   \longrightarrow H^0(X)\longrightarrow0.
\end{equation}

\begin{lem}[Koenig--Yang~{\cite[Lemma~3.3(a)]{KY}}]
\label{lem:heart_grothendieck}
Let \(\mathcal H\) be the heart of a bounded t-structure on
\(D^b(\modA)\). The inclusions induce isomorphisms
\[
 K_0(\mathcal H)
 \xrightarrow{\sim}K_0\bigl(D^b(\modA)\bigr)
 \xleftarrow{\sim}K_0(\modA).
\]
The resulting identification \(K_0(\mathcal H)\simeq K_0(\modA)\)
sends \([X]_{\mathcal H}\) to \(\sum_i(-1)^i[H^i(X)]\).
\end{lem}

We use these isomorphisms to identify the Grothendieck groups and
write \([X]\) for the resulting class in \(K_0(\modA)\).
A real weight \(u\) then defines an additive function on
\(\Ht_\theta\) by
\[
 u(X)=u(H^0(X))-u(H^{-1}(X)).
\]

\begin{prop}\label{prop:heart}
The objects \(X\in\Ht_\theta\) satisfying \(\theta(X)=0\)
form the Serre subcategory \(\W_\theta\), embedded in degree zero.
Let
\[
 q_\theta:\Ht_\theta\longrightarrow
   \Qt_\theta:=\Ht_\theta/\W_\theta
\]
be the quotient functor, and let
\[
 \pi_\theta:K_0(\modA)\longrightarrow K_0(\Qt_\theta)
\]
be the induced homomorphism under the identification of
Lemma~\ref{lem:heart_grothendieck}, so that
\[
 \pi_\theta([X])=[q_\theta X]_{\Qt_\theta}
 \qquad(X\in\Ht_\theta).
\]
Then
\begin{equation}\label{eq:positive}
 \cl\theta=\pi_\theta^*\Pos(\Qt_\theta),\qquad
 \tf\theta=\pi_\theta^*\Pos_{>0}(\Qt_\theta).
\end{equation}
\end{prop}

\begin{proof}
For \(X\in\Ht_\theta\), put \(F=H^{-1}(X)\) and \(T=H^0(X)\).
Then
\[
 \theta(T)\ge0,\qquad
 \theta(F)\le0,\qquad
 \theta(F)=0\Longleftrightarrow F=0.
\]
If \(\theta(T)=0\), then
\[
 \theta(N)=-\theta(T/N)\le0
 \qquad(N\subseteq T).
\]
Consequently,
\[
 \theta(X)=\theta(T)-\theta(F)\ge0,
\]
and
\[
 \theta(X)=0
 \Longleftrightarrow F=0\text{ and }T\in\W_\theta
 \Longleftrightarrow X\in\W_\theta.
\]
For a short exact sequence
\(0\to X'\to X\to X''\to0\) in \(\Ht_\theta\), additivity gives
\[
 X\in\W_\theta
 \quad\Longleftrightarrow\quad
 X',X''\in\W_\theta.
\]
Thus \(\W_\theta\) is Serre.

By Weibel~\cite[Chapter~II, Theorem~6.4]{Weibel}, the sequence
\begin{equation}\label{eq:local}
 K_0(\W_\theta)\longrightarrow K_0(\modA)
   \xrightarrow{\pi_\theta}K_0(\Qt_\theta)
   \longrightarrow0
\end{equation}
is exact. Hence \(\pi_\theta^*\) is injective, and a weight factors
through \(\pi_\theta\) if and only if it vanishes on \(\W_\theta\).
Since \(q_\theta(X)=0\) if and only if \(X\in\W_\theta\),
\[
 v\in\pi_\theta^*\Pos_{>0}(\Qt_\theta)
 \quad\Longleftrightarrow\quad
 \begin{cases}
 v(W)=0 & (W\in\W_\theta),\\
 v(X)>0 & (X\in\Ht_\theta\setminus\W_\theta).
 \end{cases}
\]
For \(v\in\tf\theta\), we have \(\Ht_v=\Ht_\theta\) and
\(\W_v=\W_\theta\). The preceding calculation therefore gives
\(v\in\pi_\theta^*\Pos_{>0}(\Qt_\theta)\).

Conversely, suppose that \(v\) satisfies these conditions.
For \(T\in\Tb_\theta\) and \(0\ne F\in\F_\theta\), one has
\[
 T\in\Ht_\theta,\qquad
 F[1]\in\Ht_\theta\setminus\W_\theta.
\]
Hence
\[
 \begin{aligned}
 v(T)&\ge0
 &&(T\in\Tb_\theta),\\
 v(F)&=-v(F[1])<0
 &&(0\ne F\in\F_\theta).
 \end{aligned}
\]
Since \(\Tb_\theta\) is closed under quotients and
\(\F_\theta\) is closed under submodules, their defining
inequalities give
\[
 \Tb_\theta\subseteq\Tb_v,\qquad
 \F_\theta\subseteq\F_v.
\]
The first inclusion also gives
\[
 \F_v=\Tb_v^\perp
 \subseteq\Tb_\theta^\perp=\F_\theta.
\]
Thus \(\F_v=\F_\theta\), and the torsion-pair identities yield
\[
 \Tb_v
 ={}^\perp\F_v
 ={}^\perp\F_\theta
 =\Tb_\theta.
\]
Consequently,
\[
 \W_v=\{T\in\Tb_\theta\mid v(T)=0\}=\W_\theta.
\]

For every weight \(u\) and \(M\in\Tb_u\), the torsion pair
\((\T_u,\Fb_u)\) gives
\[
 M/t_{\T_u}M\in\W_u,\qquad
 \Hom_A(\T_u,\W_u)=0.
\]
If \(M\in{}^\perp\W_u\), the quotient map
\(M\to M/t_{\T_u}M\) vanishes, so \(M=t_{\T_u}M\).
Therefore
\[
 \T_u=\Tb_u\cap{}^\perp\W_u.
\]
It follows that
\[
 \T_v=\Tb_v\cap{}^\perp\W_v
 =\Tb_\theta\cap{}^\perp\W_\theta=\T_\theta,
 \qquad
 \Fb_v=\T_v^\perp=\Fb_\theta.
\]
Thus \(v\in\tf\theta\).

The set
\[
 \pi_\theta^*\Pos(\Qt_\theta)
 =
 \{v\in\weightspace\mid
   v(W)=0\ (W\in\W_\theta),\
   v(X)\ge0\ (X\in\Ht_\theta)\}
\]
is closed and contains \(\tf\theta\), so it contains \(\cl\theta\).
For the reverse inclusion, let
\(v\in\pi_\theta^*\Pos(\Qt_\theta)\). For every \(\varepsilon>0\),
\[
 v+\varepsilon\theta
 \in\pi_\theta^*\Pos_{>0}(\Qt_\theta)=\tf\theta.
\]
Letting \(\varepsilon\to0\) gives \(v\in\cl\theta\).
\end{proof}
\subsection{The TF decomposition theorem}
\ 

\begin{thm}\label{thm:tf_decomposition}
\TFDecompositionStatement
\end{thm}

\begin{proof}[Proof of Theorem~\ref{thm:tf_decomposition}(a)]
By \eqref{eq:local}, the map
\[
 \pi_\theta^*:\Hom_\Z(K_0(\Qt_\theta),\R)
 \hookrightarrow\weightspace
\]
is injective. Put \(r=\dim_\R U_{\Qt_\theta}\le n\), choose
\(\rho_1,\ldots,\rho_r\) as in Lemma~\ref{lem:lattice_rays},
and set \(a_i=\pi_\theta^*\rho_i\). Proposition~\ref{prop:heart}
gives
\begin{equation}\label{eq:real_simplicial_closure}
 \cl\theta=\sum_{i=1}^r\Rn a_i.
\end{equation}
The \(a_i\) are linearly independent, so \(\cl\theta\) is a
pointed simplicial polyhedral cone with exactly \(r\) extreme rays.

By Proposition~\ref{prop:heart}, there is
\(\widetilde\theta\in\Pos_{>0}(\Qt_\theta)\) such that
\(\theta=\pi_\theta^*\widetilde\theta\).
Since \(\Pos(\Qt_\theta)=\sum_{i=1}^r\Rn\rho_i\), write
\[
 \widetilde\theta=\sum_{i=1}^r c_i\rho_i,
 \qquad c_i\ge0.
\]
For every nonzero \(Y\in\Qt_\theta\), we have
\[
 0<\widetilde\theta(Y)=\sum_{i=1}^r c_i\rho_i(Y).
\]
Thus the nonnegative numbers \(\rho_1(Y),\ldots,\rho_r(Y)\)
cannot all vanish, and hence
\[
 \sum_{i=1}^r\rho_i(Y)>0
 \qquad(0\ne Y\in\Qt_\theta).
\]
Thus \eqref{eq:positive} implies
\[
 \relint\cl\theta=\sum_{i=1}^r\Rp a_i
 \subseteq\tf\theta\subseteq\cl\theta,
 \qquad
 \dim\tf\theta=\dim\cl\theta=r.
\]
Moreover, since \(\rho_i(Y)\ge0\),
\[
 \cl\theta\setminus\tf\theta
 =\bigcup_{0\ne Y\in\Qt_\theta}
   \sum_{\rho_i(Y)=0}\Rn a_i.
\]
Each cone in this union is a proper face of \(\cl\theta\).
There are finitely many distinct such faces, so the complement
of \(\tf\theta\) in \(\cl\theta\) is closed.

By Lemma~\ref{lem:closure}, all weights in \(\cl\theta\) are
pairwise TF compatible. If \(0\ne x\in\Rn a_i\) and
\(x=u+v\) with \(u\bowtie v\), then
\[
 u,v\in\cl x\subseteq\cl\theta.
\]
Extremality of \(\Rn a_i\) gives \(u,v\in\Rn x\).
Hence \(x\) is a TF indecomposable vector. Conversely, if
\(x=\sum_i t_i a_i\) has at least two positive coefficients,
choose \(i\) with \(t_i>0\). Then
\[
 x=t_i a_i+\sum_{j\ne i}t_j a_j
\]
is a sum of two nonzero TF-compatible vectors in \(\cl\theta\),
neither of which lies in \(\Rn x\). Thus the TF indecomposable
vectors in \(\cl\theta\) are precisely its nonzero extreme-ray
vectors.

Let \(\eta=\sum_i\lambda_i a_i\in\cl\theta\), and put
\(J=\{i\mid\lambda_i>0\}\). The vectors
\(\lambda_i a_i\), \(i\in J\), give the required decomposition.
For any other decomposition \(\eta=\sum_{j=1}^s b_j\) into
pairwise TF-compatible TF indecomposable vectors on distinct rays,
Lemma~\ref{lem:closure} gives
\[
 b_j\in\cl\eta\subseteq\cl\theta.
\]
Each \(b_j\) therefore lies on one of the rays \(\Rn a_i\).
Uniqueness of coordinates yields
\[
 \{b_1,\ldots,b_s\}=\{\lambda_i a_i\mid i\in J\}.
\]
The replacement \(a_i\mapsto c_i a_i\), \(c_i>0\), sends
\(\lambda_i\) to \(\lambda_i/c_i\) and leaves each summand
unchanged. Finally,
\[
 |J|\le r,\qquad
 |J|=r\Longleftrightarrow\eta\in\relint\cl\theta.
\]
Since \(\Qt_0=0\), Proposition~\ref{prop:heart} gives
\(\cl0=\tf0=\{0\}\). Lemma~\ref{lem:closure} then excludes
nonzero summands in a compatible decomposition of zero.
\end{proof}

\subsection{Integral TF decompositions}
\ 

Let \(g\in\weightlattice\). Since \(g(W)=0\) for every
\(W\in\W_g\), the exact sequence \eqref{eq:local} yields a unique
homomorphism \(\widetilde g:K_0(\Qt_g)\to\Z\) such that
\[
 g=\widetilde g\circ\pi_g.
\]
By Proposition~\ref{prop:heart},
\[
 \widetilde g(Y)\in\Z_{>0}\qquad(0\ne Y\in\Qt_g).
\]

\begin{lem}\label{lem:length}
For an integral weight \(g\), the category \(\Qt_g\)
is a length category with finitely many isomorphism
classes of simple objects. If there are \(r\) such
classes, then \(K_0(\Qt_g)\simeq\Z^r\), and
\(\ker\pi_g\) is a saturated subgroup of
\(K_0(\modA)\) of rank \(n-r\).
\end{lem}

\begin{proof}
By Proposition~\ref{prop:heart}, the integer-valued additive
function \(\widetilde g\) is positive on every nonzero object
of \(\Qt_g\). Hence every strict filtration of \(Y\in\Qt_g\)
has length at most \(\widetilde g(Y)\), and \(\Qt_g\) is a
length category.

If
\(\{U_i\}_{i\in I}\) represents its simple isomorphism classes,
the Jordan--H\"older theorem gives
\[
 K_0(\Qt_g)=\bigoplus_{i\in I}\Z[U_i]_{\Qt_g}.
\]
By \eqref{eq:local}, this group is a quotient of
\(K_0(\modA)\simeq\Z^n\), so \(|I|=r\le n\). Consequently,
\[
 K_0(\modA)/\ker\pi_g\simeq\Z^r,
 \qquad \operatorname{rank}\ker\pi_g=n-r.
\]
The quotient is torsion-free, so \(\ker\pi_g\) is saturated.
\end{proof}

\begin{proof}[Proof of Theorem~\ref{thm:tf_decomposition}(b)]
Let \(U_1,\ldots,U_r\) represent the isomorphism classes of
simple objects of \(\Qt_g\), and let \(\rho_1,\ldots,\rho_r\)
be the basis of \(\Hom_\Z(K_0(\Qt_g),\Z)\) dual to
\([U_1]_{\Qt_g},\ldots,[U_r]_{\Qt_g}\). Set
\begin{equation}\label{eq:integral_generators}
 a_i=\pi_g^*\rho_i,\qquad
 m_i=\widetilde g(U_i)\in\Z_{>0}.
\end{equation}
For \(Y\in\Qt_g\), the value \(\rho_i(Y)\) is the multiplicity
of \(U_i\) in a composition series of \(Y\). Thus every
real-valued additive function \(f\) on \(\Qt_g\) satisfies
\[
 f(Y)=\sum_{i=1}^r\rho_i(Y)f(U_i).
\]
Hence
\[
 \begin{aligned}
 f\in\Pos(\Qt_g)
 &\Longleftrightarrow f(U_i)\ge0\quad(1\le i\le r),\\
 f\in\Pos_{>0}(\Qt_g)
 &\Longleftrightarrow f(U_i)>0\quad(1\le i\le r).
 \end{aligned}
\]
Proposition~\ref{prop:heart} gives
\begin{equation}\label{eq:integral_cone_class}
 g=\sum_{i=1}^r m_i a_i,\qquad
 \cl g=\sum_{i=1}^r\Rn a_i,\qquad
 \tf g=\sum_{i=1}^r\Rp a_i.
\end{equation}
The \(a_i\) are integral and linearly independent, since
\(\pi_g^*\) is injective. In particular, \(r=\dim\tf g\).

Choose \(z_i\in K_0(\modA)\) with \(\pi_g(z_i)=[U_i]_{\Qt_g}\).
Then
\[
 a_j(z_i)=\delta_{ij}.
\]
For \(v=\sum_i t_i a_i\in\weightlattice\), evaluation at
\(z_i\) gives \(t_i=v(z_i)\in\Z\). Therefore
\begin{equation}\label{eq:intersection_lattice}
 \weightlattice\cap\Span_\R\cl g
 =\bigoplus_{i=1}^r\Z a_i.
\end{equation}
The equality \(a_i(z_i)=1\) proves that
each \(a_i\) is primitive. By part~(a) and
Lemma~\ref{lem:closure}, the \(a_i\) are pairwise TF-compatible
integral TF indecomposable vectors.

Uniqueness follows from part~(a) and the primitivity of the \(a_i\).

For a rational weight \(u\), choose \(d\in\Z_{>0}\) such that
\(du\in\weightlattice\). Since positive scaling preserves
TF equivalence, \eqref{eq:integral_cone_class} gives
\[
 \tf u
 =\tf{du}
 =\relint\cl{du}
 =\relint\cl u.
\]
\end{proof}

\begin{cor}\label{cor:primitive}
A nonzero \(a\in\weightlattice\) is an integral TF
indecomposable vector if and only if it is primitive and
\(\dim\tf a=1\).
\end{cor}

\begin{proof}
Write \(a=\sum_{i=1}^s m_i b_i\) as in
Theorem~\ref{thm:tf_decomposition}(b), so \(s=\dim\tf a\).
If \(a\) is an integral TF indecomposable vector, uniqueness
gives \(s=1\) and \(m_1=1\).
Conversely, if \(a\) is primitive and \(\dim\tf a=1\), then
\(a=m_1b_1\), and primitivity gives \(m_1=1\).
\end{proof}

\begin{cor}\label{cor:boolean_interval}
Let \(g=\sum_{i=1}^r m_i a_i\) be the decomposition of
Theorem~\ref{thm:tf_decomposition}(b), and put
\[
 g_J=\sum_{j\in J}a_j
 \qquad\bigl(J\subseteq\{1,\ldots,r\}\bigr).
\]
Then
\begin{equation}\label{eq:boolean_tf_faces}
 \begin{aligned}
 \cl g
 &=\bigsqcup_{J\subseteq\{1,\ldots,r\}}\tf{g_J},\\
 \tf{g_J}
 &=\relint\left(\sum_{j\in J}\Rn a_j\right).
 \end{aligned}
\end{equation}
The closures of these classes are exactly the faces of
\(\cl g\), with inclusion corresponding to the Boolean
lattice of subsets of \(\{1,\ldots,r\}\).
There are exactly \(2^r\) TF classes in \(\cl g\).
Each has an integral representative, and rational weights
are dense in each one.
\end{cor}

\begin{proof}
For every \(J\subseteq\{1,\ldots,r\}\), the expression
\(g_J=\sum_{j\in J}a_j\) is its integral TF decomposition.
Theorem~\ref{thm:tf_decomposition}(b) therefore gives
\[
 \cl{g_J}=\sum_{j\in J}\Rn a_j,
 \qquad
 \tf{g_J}=\sum_{j\in J}\Rp a_j.
\]
Since the \(a_i\) are linearly independent, these cones
are precisely the faces of \(\cl g\), whose relative
interiors partition \(\cl g\). Moreover,
\[
 \cl{g_J}\subseteq\cl{g_K}
 \quad\Longleftrightarrow\quad J\subseteq K.
\]
This proves \eqref{eq:boolean_tf_faces}, the Boolean
lattice assertion, and the count \(2^r\).
Finally, each \(\tf{g_J}\) contains the integral weight
\(g_J\), and
\[
 \sum_{j\in J}\Q_{>0}a_j
 \quad\text{is dense in}\quad
 \sum_{j\in J}\Rp a_j=\tf{g_J}.
\]
\end{proof}

\begin{rem}\label{rem:HY}
Suppose that \(k\) is algebraically closed.
For every nonzero integral weight \(g\), Haerizadeh and
Yassemi~\cite[Conjecture~1.7]{HY} conjectured the following.
\begin{enumerate}
\renewcommand{\labelenumi}{(\arabic{enumi})}
\item Rational weights are dense in \(\tf g\).
\item The canonical cone is one-dimensional precisely when
the TF class is a ray,
\[
 \dim\ccan(g)=1
 \quad\Longleftrightarrow\quad
 \tf g=\Rp g.
\]
\item Only finitely many TF classes admitting integral
representatives are contained in \(\cl g\).
\end{enumerate}

Corollary~\ref{cor:boolean_interval} gives a positive answer to ~(1) and~(3).
More precisely, if \(r=\dim\tf g\), then \(\cl g\) contains
exactly \(2^r\) TF classes. 

Part~(2) fails for the example constructed by
aurthors in ~\cite{YZ}; this implication is explained
in Section~\ref{sec:canonical}.
\end{rem}

\section{Finite realization and canonical decompositions}
\label{sec:finite}\label{sec:newton}

For an integral weight \(g\), we construct \(M_g\) from the simple
objects of \(\Qt_g\) and the \(g\)-stable modules.

\subsection{Signed lifts and numerical coordinates}
\ 

\label{sec:finite_lifts}

\begin{lem}\label{lem:signed_lifts}
Let \(\theta\) be a real weight and \(U\) a simple object of
\(\Qt_\theta\). There are an indecomposable module \(X\) and
\(\varepsilon\in\{1,-1\}\) such that
\[
\begin{array}{lll}
\varepsilon=1, & X\in\T_\theta, & q_\theta X\simeq U,\\
\text{or}\quad\varepsilon=-1, & X\in\F_\theta,
   & q_\theta(X[1])\simeq U.
\end{array}
\]
Such a pair \((X,\varepsilon)\) is a signed lift of \(U\).
It satisfies \(\pi_\theta(\varepsilon[X])=[U]_{\Qt_\theta}\).
\end{lem}

\begin{proof}
Choose \(Z\in\Ht_\theta\) with \(q_\theta Z\simeq U\).
Applying \(q_\theta\) to \eqref{eq:hrs} gives
\[
 0\longrightarrow q_\theta(F[1])\longrightarrow U
 \longrightarrow q_\theta T\longrightarrow0,
 \qquad F=H^{-1}(Z),\quad T=H^0(Z).
\]
If \(q_\theta(F[1])\ne0\), simplicity gives
\(q_\theta(F[1])\simeq U\), so take \(X=F\) and
\(\varepsilon=-1\). Otherwise \(q_\theta T\simeq U\).
Put \(X=t_{\T_\theta}T\). Its torsion sequence in \(\Ht_\theta\)
satisfies
\[
 0\longrightarrow X\longrightarrow T\longrightarrow T/X
 \longrightarrow0,
 \qquad X\in\T_\theta,\quad
 T/X\in\Tb_\theta\cap\Fb_\theta=\W_\theta.
\]
Hence \(q_\theta X\simeq q_\theta T\simeq U\), and we take
\(\varepsilon=1\).

If \(X=X'\oplus X''\) with \(X',X''\ne0\), then
\[
 \varepsilon\theta(X')>0,\qquad
 \varepsilon\theta(X'')>0.
\]
By Proposition~\ref{prop:heart}, both summands have nonzero images
in \(\Qt_\theta\), after shifting by one when \(\varepsilon=-1\).
This contradicts simplicity of \(U\). Thus \(X\) is indecomposable,
and \([X[1]]=-[X]\) gives \(\pi_\theta(\varepsilon[X])=[U]_{\Qt_\theta}\).
\end{proof}

Fix \(g\in\weightlattice\), and put \(r=\dim\tf g\).
For the simple objects \(U_i\) and multiplicity weights \(a_i\)
in \eqref{eq:integral_generators}, choose signed lifts
\((X_i,\varepsilon_i)\). Then
\begin{equation}\label{eq:signed_duality}
 a_j(X_i)=\varepsilon_i\delta_{ij}.
\end{equation}
By \eqref{eq:local} and Lemmas~\ref{lem:wide_stable} and~\ref{lem:length},
\[
 \ker(\pi_g\otimes\R)
 =\Span_\R\{[B]\mid B\text{ is }g\text{-stable}\}
 =\bigcap_{i=1}^r\ker a_i
\]
has dimension \(n-r\). Choose \(g\)-stable modules
\(B_1,\ldots,B_{n-r}\) whose classes form a real basis of this kernel.

\begin{prop}\label{prop:finite_linear_test}
The classes \([B_1],\ldots,[B_{n-r}],[X_1],\ldots,[X_r]\)
form a basis of \(K_0(\modA)_\R\). Their representatives are
pairwise nonisomorphic indecomposable modules. For every real weight \(u\),
\begin{align*}
u\in\cl g
&\quad\Longleftrightarrow\quad
u(B_j)=0\ \text{for every }j,\quad
\varepsilon_i u(X_i)\ge0\ \text{for every }i,\\
u\in\tf g
&\quad\Longleftrightarrow\quad
u(B_j)=0\ \text{for every }j,\quad
\varepsilon_i u(X_i)>0\ \text{for every }i.
\end{align*}
\end{prop}

\begin{proof}
For a relation
\[
 \sum_j s_j[B_j]+\sum_i t_i[X_i]=0,
\]
Applying \(a_i\) to this relation gives \(\varepsilon_i t_i=0\).
Thus every \(t_i=0\), and linear independence of the \(\{[B_j]\}_{j\in[1,n-r]}\)
gives every \(s_j=0\). Thus this classes form a basis.

The \(X_i\) are indecomposable by Lemma~\ref{lem:signed_lifts}.
If \(B_j=B'\oplus B''\) with \(B',B''\ne0\), stability gives
\[
 0=g(B_j)=g(B')+g(B'')<0,
\]
a contradiction. Since their classes are linearly independent, the modules are pairwise nonisomorphic.

If \(u(B_j)=0\) for every \(j\), evaluation on this basis and
\eqref{eq:signed_duality} give
\[
 u=\sum_{i=1}^r\varepsilon_i u(X_i)a_i.
\]
The two assertions now follow from \eqref{eq:integral_cone_class}.
\end{proof}

\subsection{Proof of finite realization}
\ 

\label{sec:finite_detector}

For a finite family of modules \(M_t\), the Minkowski identity
\eqref{eq:submodule_minkowski} gives
\begin{equation}\label{eq:newton_sums}
\begin{aligned}
F_g\Bigl(\bigoplus_t M_t\Bigr)
 &=\sum_t F_g(M_t),\\
N_{P_{\oplus_t M_t}}
 \Bigl(F_g\Bigl(\bigoplus_t M_t\Bigr)\Bigr)
 &=\bigcap_t N_{P_{M_t}}(F_g(M_t)).
\end{aligned}
\end{equation}
Indeed, for \(x_t\in P_{M_t}\),
\[
 f_{\oplus_t M_t}(u)-u\Bigl(\sum_t x_t\Bigr)
 =\sum_t\bigl(f_{M_t}(u)-u(x_t)\bigr)\ge0.
\]
Equality holds if and only if \(x_t\in F_u(M_t)\) for every \(t\),
which gives both identities.

\begin{thm}\label{thm:exact_detector}
\FiniteRealizationStatement
\end{thm}

\begin{proof}[Proof of Theorem~\ref{thm:exact_detector}]
Set
\[
 M_g=\bigoplus_{j=1}^{n-r}B_j\ \oplus\
      \bigoplus_{i=1}^r X_i,
 \qquad b_g=\sum_{\varepsilon_i=1}[X_i].
\]
By Proposition~\ref{prop:finite_linear_test}, \(M_g\) has exactly
\(n\) pairwise nonisomorphic indecomposable summands. Moreover,
\[
 0,[B_1],\ldots,[B_{n-r}],[X_1],\ldots,[X_r]\in P_{M_g},
\]
so \(\dim P_{M_g}=n\).

Stability of \(B_j\) and the defining conditions on \(X_i\) give
\[
 F_g(B_j)=\conv\{0,[B_j]\},\qquad
 F_g(X_i)=
 \begin{cases}
 \{[X_i]\},&\varepsilon_i=1,\\
 \{0\},&\varepsilon_i=-1.
 \end{cases}
\]
Thus \eqref{eq:newton_sums} yields
\[
 F_g(M_g)=b_g+\sum_{j=1}^{n-r}\conv\{0,[B_j]\}.
\]
Since the \([B_j]\) are linearly independent, this is a translated
parallelotope of dimension \(n-r\).

Lemma~\ref{lem:closure} gives
\(\cl g\subseteq N_{P_{M_g}}(F_g(M_g))\). Conversely, if
\(u\in N_{P_{M_g}}(F_g(M_g))\), then \eqref{eq:newton_sums} gives
\[
 F_g(B_j)\subseteq F_u(B_j),\qquad
 F_g(X_i)\subseteq F_u(X_i).
\]
Comparison of the endpoints \(0,[B_j]\) and \(0,[X_i]\) gives
\[
 u(B_j)=0,\qquad \varepsilon_i u(X_i)\ge0.
\]
Proposition~\ref{prop:finite_linear_test} implies \(u\in\cl g\).
Hence
\[
 N_{P_{M_g}}(F_g(M_g))=\cl g.
\]
Lemma~\ref{lem:normal_face} and Theorem~\ref{thm:tf_decomposition}(b)
then give
\[
 \{u\in\weightspace\mid F_u(M_g)=F_g(M_g)\}
 =\relint N_{P_{M_g}}(F_g(M_g))=\tf g.
\]

If a real TF class contains a rational weight \(u\), choose
\(d\in\Z_{>0}\) with \(g=du\in\weightlattice\). Then
\(\tf u=\tf g\), and the construction above realizes this class.
Conversely, if a TF class is the locus exposing a nonempty face
\(F\) of \(P_M\), Lemma~\ref{lem:normal_face} identifies it with
\(\relint N_{P_M}(F)\). Since \(P_M\) is a lattice polytope,
this relative interior contains a rational weight.
\end{proof}

\begin{rem}\label{rem:direct_sums}
Let \(M=\bigoplus_{i=1}^s M_i\), where \(M_i\in\modA\)
and \(s\ge1\). By \eqref{eq:submodule_minkowski}, for every
real weight \(u\),
\begin{equation}\label{eq:newton_sums}
 \begin{aligned}
 F_u(M)
 &=\sum_{i=1}^s F_u(M_i),\\
 N_{P_M}\bigl(F_u(M)\bigr)
 &=\bigcap_{i=1}^s
   N_{P_{M_i}}\bigl(F_u(M_i)\bigr).
 \end{aligned}
\end{equation}
\end{rem}

\begin{cor}\label{cor:normal_criterion}
For every \(g\in\weightlattice\),
\[
 \max_{M\in\modA}\dim F_g(M)=n-\dim\tf g.
\]
A nonzero integral weight \(g\) is an outer facet normal of a
full-dimensional submodule polytope if and only if
\(\dim\tf g=1\). If \(g\) is primitive in \(\weightlattice\),
these conditions are equivalent to integral TF indecomposability.
\end{cor}

\begin{proof}
For every \(M\in\modA\), Lemmas~\ref{lem:closure} and
\ref{lem:normal_face} give
\[
 \dim F_g(M)
 =n-\dim N_{P_M}(F_g(M))
 \le n-\dim\cl g
 =n-\dim\tf g.
\]
Equality holds for \(M=M_g\) by Theorem~\ref{thm:exact_detector}.
For \(g\ne0\), one has \(\dim\tf g\ge1\), so a facet can
occur only when \(\dim\tf g=1\). Conversely, this equality makes
\(F_g(M_g)\) a facet of the full-dimensional polytope \(P_{M_g}\).
The primitive case follows from Corollary~\ref{cor:primitive}.
\end{proof}

If \(g\ne0\) and \(\dim F_g(M)=n-1\), let
\(S=\bigoplus_{i=1}^n S_i\). By \eqref{eq:submodule_minkowski}
and \eqref{eq:newton_sums},
\[
 \dim P_{M\oplus S}=n,\qquad
 n-1\le\dim F_g(M\oplus S)\le n-1.
\]
Thus every weight exposing a codimension-one face also occurs as
a facet normal of a full-dimensional submodule polytope.

\subsection{Canonical cones}
\ 

\label{sec:canonical}\label{sec:pre_canonical}

Assume for the rest of this section that \(k\) is algebraically
closed. We use the presentation spaces and directed invariants
defined in the Introduction.

For \(u,v\in K_0(\projA)\),
\(b\in\operatorname{PHom}_A(u)\), and
\(e\in\operatorname{PHom}_A(v)\), put
\(P_\pm=P_\pm(u)\) and \(Q_\pm=P_\pm(v)\). The map
\begin{equation}\label{eq:presentation_cokernel}
\begin{aligned}
 d_{b,e}:\Hom_A(P_-,Q_-)\oplus\Hom_A(P_+,Q_+)
 &\longrightarrow\Hom_A(P_-,Q_+),\\
 (s,t)&\longmapsto es-tb
\end{aligned}
\end{equation}
satisfies
\[
 \Hom_{K^b(\projA)}(D_b,D_e[1])
 \simeq\operatorname{coker}d_{b,e}.
\]
Consequently,
\[
 E_A(u,v)=\dim_k\Hom_A(P_-,Q_+)
          -\max_{(b,e)}\operatorname{rank}d_{b,e}.
\]
The entries of \(d_{b,e}\) are polynomial in \(b,e\), so its
maximal-rank locus is nonempty and open in the irreducible affine
space \(\operatorname{PHom}_A(u)\times\operatorname{PHom}_A(v)\).
Thus \(E_A(u,v)\) is attained on a dense open subset.

Asai and Iyama~\cite[Proposition~3.12(a)]{AI}, applied to
\(A^{\mathrm{op}}\), give
\[
 E_A(u,v)=0\quad\Longrightarrow\quad\T_v\subseteq\Tb_u.
\]
For \(g\in K_0(\projA)\) and \(m\ge1\), let
\(mg=g_1+\cdots+g_s\) be a canonical decomposition.
By Derksen and Fei~\cite[Theorem~4.4]{DF} and
Asai and Iyama~\cite[Proposition~2.21(a)]{AI},
\[
 E_A(g_i,g_j)=0\qquad(i\ne j).
\]
Hence the \(g_i\) are pairwise TF compatible, and
Lemma~\ref{lem:closure} gives \(g_i\in\cl{mg}=\cl g\).
Varying \(m\) yields
\begin{equation}\label{eq:universal_obstruction}
 \ccan(g)\subseteq\cl g
 \subseteq N_{P_M}(F_g(M))
 \qquad(M\in\modA).
\end{equation}

\begin{thm}\label{thm:canonical}
\CanonicalConeStatement
\end{thm}

\begin{proof}[Proof of Theorem~\ref{thm:canonical}]
Suppose \(\ccan(g)=N_{P_M}(F)\) for a nonempty face \(F\).
Since \(g\in\ccan(g)\), one has \(F\subseteq F_g(M)\).
Together with \eqref{eq:universal_obstruction}, this gives
\[
 \ccan(g)\subseteq\cl g
 \subseteq N_{P_M}(F_g(M))
 \subseteq N_{P_M}(F)=\ccan(g).
\]
Thus \(\ccan(g)=\cl g\). Conversely, if this equality holds,
Theorem~\ref{thm:exact_detector} gives
\[
 \ccan(g)=\cl g=N_{P_{M_g}}(F_g(M_g)).
\]
\end{proof}

The next example applies this criterion to the counterexample of
Yan and Zhu~\cite{YZ} to the canonical-cone conjecture of
Asai and Iyama~\cite[Conjecture~1.2]{AI}.

\subsection{The four-vertex example}
\ 

\label{sec:fourvertex}

Let \(K_3\) have three arrows from \(1\) to \(2\), and put
\[
 B=\C K_3,\qquad
 \Lambda=B\otimes_\C\C(s\longrightarrow t).
\]
A \(\Lambda\)-module is a morphism \(X\to Y\) of \(B\)-modules.
The two copies of \(K_3\) are joined by vertical arrows, with
relations making the three squares commute. In the vertex order
\((1,s),(2,s),(1,t),(2,t)\), set
\[
 h=(1,-2),\qquad p=(h,0),\qquad q=(0,h),\qquad w=p+q.
\]
Thus \(p(X\to Y)=h(X)\) and \(q(X\to Y)=h(Y)\).

\begin{prop}\label{prop:fourvertex_data}
The weights \(p,q\) are integral TF indecomposable vectors, and
\begin{equation}\label{eq:yz_data}
 \tf w=\Rp p+\Rp q,\qquad
 \operatorname{ind}(mw)=\{mw\}\quad(m\ge1).
\end{equation}
For positive integers \(a,b\),
\[
 E_\Lambda(ap,bq)=0,\qquad E_\Lambda(bq,ap)=ab.
\]
\end{prop}

\begin{proof}
Yan and Zhu~\cite[Corollary~2.2 and Propositions~4.1,~5.1]{YZ}
give \eqref{eq:yz_data} and the two identities for \(E_\Lambda\).
Thus \(\cl w=\Rn p+\Rn q\). Since \(p,q\) are primitive
and generate its two extreme rays, Theorem~\ref{thm:tf_decomposition}(b)
makes them integral TF indecomposable vectors.
\end{proof}

The TF decomposition of \(w\) is \(w=p+q\), whereas
\[
 \ccan(w)=\Rn w\subsetneq\Rn p+\Rn q=\cl w.
\]
Theorem~\ref{thm:canonical} therefore excludes a normal-cone
realization of \(\ccan(w)\). Theorem~\ref{thm:exact_detector}
gives a module \(M_w\) with four pairwise nonisomorphic
indecomposable summands such that
\[
 \dim P_{M_w}=4,\qquad \dim F_w(M_w)=2,\qquad
 N_{P_{M_w}}(F_w(M_w))=\cl w,
\]
where \(F_w(M_w)\) is a translated parallelotope.
By Corollary~\ref{cor:normal_criterion}, \(p,q\) are facet normals,
and
\[
 \max_{M\in\operatorname{mod}\Lambda}\dim F_{mw}(M)=2
 \qquad(m\ge1).
\]
Thus every \(mw\) is generically indecomposable and nonnormal.

By \eqref{eq:local} and Lemma~\ref{lem:length},
\[
 \dim_\R\Span_\R\{[M]\mid M\in\W_w\}
 =2\ne4-\dim\ccan(w)=3.
\]
This contradicts the dimension formula conjectured by
Asai and Iyama~\cite[Conjecture~5.5]{AI}. The inequality
\(\dim\ccan(w)=1<2=\dim\tf w\) also contradicts part~(2) of
the conjecture of Haerizadeh and Yassemi~\cite[Conjecture~1.7]{HY}.
Corollary~\ref{cor:boolean_interval} gives the four TF classes in
\(\cl w\),
\[
 \{0\},\qquad\Rp p,\qquad\Rp q,\qquad\Rp p+\Rp q.
\]

For \(a,b>0\), one has \(ap,bq\in\cl w\), so
Lemma~\ref{lem:closure} gives \(ap\bowtie bq\).
For positive integers \(a,b\), however,
\[
 E_\Lambda(ap,bq)=0<E_\Lambda(bq,ap)=ab.
\]
Thus TF compatibility does not imply the generic direct-sum criterion.

\section*{Acknowledgements}

We thank Professor Sota Asai for his helpful comments and suggestions,
which motivated the investigation undertaken in this paper.

\section*{Declaration of AI use}

Following our construction of a counterexample to the TF-cone
conjecture, we began, at Professor Sota Asai's suggestion, to seek
a decomposition theory determined by TF equivalence. In the initial
stage, we established a TF-compatibility criterion and the integral
decomposition theorem stated in Theorem~\ref{main:int}(b), from
which we obtained Theorems~\ref{main:newton} and~\ref{main:canonical}.

To extend this theory to arbitrary real weights, we explored possible
approaches through discussions with GPT (OpenAI). These discussions
helped us identify the relevance of Riesz space theory and the
decomposition of finite-dimensional vector lattices, leading to
a unified treatment of TF decompositions for real weights.

Further discussions with GPT also helped us recognize that a real
TF equivalence class need not coincide with the relative interior
of its closure. We intend to investigate this boundary behavior
more systematically in subsequent work.

GPT also assisted with drafting the manuscript and improving its
exposition and language. The authors reviewed and revised the
AI-assisted material and take full responsibility for the
mathematical content and the final manuscript.

\bibliographystyle{amsplain-url}
\bibliography{references}

\end{document}